\documentclass[11pt]{amsart}
\usepackage[utf8]{inputenc}
\usepackage[T1]{fontenc}
\usepackage{amssymb,amsmath,amsthm}
\usepackage{tikz-cd}
\usepackage{enumitem}
\setlist[enumerate,1]{wide, labelwidth=!, labelindent=0pt,
  label=(\arabic*), ref=\arabic*, font=\upshape,
  itemsep=\smallskipamount, topsep=\smallskipamount}
\usepackage[colorlinks=true,linkcolor=blue,citecolor=blue,urlcolor=blue]{hyperref}

\numberwithin{equation}{section}
\newtheorem{theorem}{Theorem}[section]
\newtheorem{proposition}[theorem]{Proposition}
\newtheorem{lemma}[theorem]{Lemma}
\newtheorem{corollary}[theorem]{Corollary}
\theoremstyle{remark}
\newtheorem{remark}[theorem]{Remark}
\newtheorem{example}[theorem]{Example}

\newcommand{\D}{\mathcal{D}}
\newcommand{\T}{\mathcal{T}}
\newcommand{\Tc}{\mathcal{T}^{c}}
\newcommand{\C}{\mathcal{C}}

\newcommand{\Z}{\mathbb{Z}}
\newcommand{\Q}{\mathbb{Q}}
\newcommand{\Mod}{\operatorname{Mod}}
\newcommand{\Hom}{\operatorname{Hom}}

\newcommand{\Img}{\operatorname{Im}}
\newcommand{\Ker}{\operatorname{Ker}}

\newcommand{\Prod}{\operatorname{Prod}}

\newcommand{\Def}{\operatorname{Def}}
\newcommand{\Ann}{\operatorname{Ann}}
\newcommand{\classbox}[1]{\left\{\text{\small\begin{tabular}{@{}c@{}}#1\end{tabular}}\right\}}

\allowdisplaybreaks

\begin{document}

\title[Definable subcategories]{Definable subcategories of compactly generated triangulated categories}

\author{Simion Breaz}
\address{Babe\c{s}-Bolyai University, Faculty of Mathematics and Computer Science,
	Str. Mihail Kog\u{a}lniceanu 1, 400084, Cluj-Napoca, Romania}
\email{simion.breaz@ubbcluj.ro}

\date{\today}



\begin{abstract}
We prove that a subcategory of a compactly generated triangulated category is definable, i.e.\ it is the class of zeros of a set of coherent functors, if and only if it is closed under products, pure subobjects and pure quotients. More precisely, the definable subcategory generated by a class $\D$ consists of the pure subobjects of the pure quotients of the products of objects of $\D$. The first statement was known for triangulated categories with an enhancement.
\end{abstract}

\maketitle

\section{Introduction}\label{sec:intro}

In this paper $\T$ will be a compactly generated triangulated category, and $\Tc$ denotes the subcategory of its compact objects. All subcategories are full and closed under isomorphisms. A functor $F\colon\T\to\mathrm{Ab}$ is \emph{coherent} if it has a presentation
\[
\Hom_\T(D,-)\to\Hom_\T(C,-)\to F\to0
\]
with $C,D\in\Tc$. Following Krause \cite[Definition~7.1]{KrauseCoherent}, a subcategory $\D$ of $\T$ is \emph{definable} if there is a family $(F_i)_{i\in I}$ of coherent functors such that $\D=\{X\in\T\mid F_i(X)=0\text{ for all }i\in I\}$.

Let $H\colon\T\to\Mod\Tc$, $H(X)=\Hom_\T(-,X)|_{\Tc}$, be the restricted Yoneda functor. A morphism $f$ of $\T$ is a \emph{pure monomorphism} (\emph{pure epimorphism}) if $H(f)$ is a monomorphism (an epimorphism). In this case the domain (the codomain) of $f$ is a \emph{pure subobject} (a \emph{pure quotient}) of the other object. Since $f$ is a pure monomorphism if and only if its cone $Y\to Z$ is a pure
epimorphism, the pure subobjects and the pure quotients come from the triangles $X\to Y\to Z\to\Sigma X$ which $H$ sends to short exact sequences. An object $E$ is \emph{pure-injective} if every pure monomorphism $E\to Y$ splits.

In a locally finitely presented category, the definable subcategories are the subcategories closed under products, pure subobjects and directed colimits, see \cite[Theorem~12.2.5]{KrauseBook}. In $\T$ the definable subcategories are closed under products, coproducts, pure subobjects and pure quotients, and it is known that these conditions characterize the definable subcategories under some stronger assumptions about $\T$, see \cite[Section~4.1]{AMV}. For instance, if the Brown--Adams representability is valid for $\T$ (i.e.\ every cohomological functor $(\Tc)^{\mathrm{op}}\to\mathrm{Ab}$ is isomorphic to $H(X)$ for some $X\in\T$, and every morphism $H(X)\to H(Y)$ is induced by a morphism $X\to Y$), the characterization follows from \cite[Theorem~7.5]{KrauseCoherent}. Moreover, Laking proved that
if $\T$ is the base of a strong and stable derivator, then the definable subcategories are the subcategories closed under products, pure subobjects and directed homotopy colimits \cite[Theorem~3.12]{Laking}, and in this case the directed homotopy colimits can be replaced by the pure quotients, see \cite[Theorem~4.7]{LakingVitoria} (see also  \cite[Proposition~6.8]{BirdWilliamsonDuality}, \cite[Remark~8.8]{SaorinStovicek} or
\cite[Theorem~2.16]{PrestWagstaffe}). We show that the property is valid for all compactly generated triangulated categories.

\begin{theorem}\label{thm:main}
Let $\T$ be a compactly generated triangulated category. The following are equivalent for a subcategory $\D$ of $\T$:
\begin{enumerate}
\item $\D$ is definable,
\item $\D$ is closed under products, pure subobjects and pure quotients,
\item $\D$ is closed under products and pure subobjects, and every pure-injective object which is a pure quotient of an object of $\D$ is in $\D$.
\end{enumerate}
\end{theorem}

Every class $\D$ of objects of $\T$ is contained in a smallest definable subcategory $\Def(\D)$, see Proposition~\ref{prop:ann}. The proof of the theorem is based on the fact that a pure-injective object belongs to $\Def(\D)$ if and only if it is a pure quotient of a product of objects of $\D$ (Proposition~\ref{prop:def}).

We also prove that in Theorem~\ref{thm:main} the pure quotients can be replaced by double duals. The double dual of an object $X$ is a pure-injective object of $\T$ which is associated with the character bidual of the functor $H(X)$ by the Brown representability theorem, and $X$ is a pure subobject of its double dual. A subcategory of $\T$ is definable if and only if it is closed under products, pure subobjects and double duals, and here the products can be replaced by coproducts (Proposition~\ref{prop:double}).

Some consequences are presented in Section~\ref{sec:cons}.  For instance, the definable subcategories of $\T$ correspond to the hereditary torsion-free classes of finite type of $\Mod\Tc$ \cite[Theorem~3.6]{PrestWagstaffe}.
In Theorem~\ref{thm:classes} we include this in a list of three correspondences between subcategories of $\Mod\Tc$ and subcategories of $\T$ closed under pure subobjects.

\section{Definable subcategories}\label{sec:definable}

We use the following facts, see \cite[Section~1]{KrauseSmashing}. The category $\Mod\Tc$ is a locally coherent Grothendieck category. The functor $H$ is homological, i.e.\ it sends the triangles to exact sequences, it preserves products and coproducts, and it reflects isomorphisms. An object $P$ of $\T$ is pure-injective if and only if $H(P)$ is injective, every injective object of $\Mod\Tc$ is isomorphic to $H(P)$ for a pure-injective object $P$, unique up to isomorphism, and
\[
\Hom_\T(Y,P)\cong\Hom(H(Y),H(P))
\]
for every $Y\in\T$ and every pure-injective $P$. The same isomorphism holds for $Y\in\Tc$ and arbitrary $P$, by the Yoneda lemma.

The definable subcategories can be described by morphisms of $\Tc$.
For a class $\D$ of objects of $\T$ let
\[
\Ann(\D)=\{e\mid e\text{ is a morphism of }\Tc\text{ and }\Hom_\T(e,D)=0\text{ for all }D\in\D\}.
\]
This is an ideal of $\Tc$.
The following result can be found in \cite[Section~7]{KrauseCoherent}, \cite[Lemma~3.1]{PrestWagstaffe}, and \cite[Proposition~8.6]{SaorinStovicek}.

\begin{proposition}\label{prop:ann}
\begin{enumerate}
\item A subcategory $\D$ of $\T$ is definable if and only if there is a set $\Phi$ of morphisms of $\Tc$ such that $\D$ is the class of the objects $X$ of $\T$ with $\Hom_\T(e,X)=0$ for all $e\in\Phi$.
\item If $\D$ is a class of objects of $\T$, then the smallest definable subcategory $\Def(\D)$ which contains $\D$ is the class of the objects $X$ of $\T$ with $\Hom_\T(e,X)=0$ for all $e\in\Ann(\D)$.
\end{enumerate}
\end{proposition}

\begin{lemma}[{\cite[Section~4.1]{AMV}, \cite[Proposition~8.6]{SaorinStovicek}}]\label{lem:closure}
The definable subcategories of $\T$ are closed under products, coproducts, pure subobjects, pure quotients and pure-injective envelopes.
\end{lemma}

In the rest of this section $\D$ is a class of objects of $\T$.

\begin{lemma}\label{lem:approx}
For every $C\in\Tc$ there are a product $Y_C$ of objects of $\D$ and a morphism $w_C\colon C\to Y_C$ such that:
\begin{enumerate}
\item for every morphism $e\colon B\to C$ of $\Tc$ we have $w_Ce=0$ if and only if $e\in\Ann(\D)$;
\item if $P\in\Def(\D)$ is pure-injective, then every morphism $C\to P$ can be factorized through $w_C$.
\end{enumerate}
\end{lemma}

\begin{proof}
(1) We fix a skeleton of $\Tc$. Let $S_C$ be the set of all morphisms $e\colon B\to C$ such that $B$ is in this skeleton and $e\notin\Ann(\D)$. For every $e\in S_C$ we choose an object $D_e\in\D$ and a morphism $w_e\colon C\to D_e$ such that $w_ee\neq0$. Let $Y_C=\prod_{e\in S_C}D_e$, with the canonical projections $\pi_e$, and let $w_C\colon C\to Y_C$ be the morphism induced by the family $\{w_e\mid e\in S_C\}$:
\[
\begin{tikzcd}
B\arrow[r,"e"]&C\arrow[r,"w_C"]\arrow[dr,"w_e"']&Y_C\arrow[d,"\pi_e"]\\
&&D_e
\end{tikzcd}
\]
If $S_C$ is empty, then $Y_C=0$ is the empty product and $w_C=0$. In this case the conclusion is obvious.

Let $e\colon B\to C$ be a morphism of $\Tc$. We can suppose that $B$ is in the fixed skeleton. If $e\notin\Ann(\D)$, then $e\in S_C$. If $\pi_e\colon Y_C\to D_e$ is the canonical projection, then $\pi_ew_Ce=w_ee\neq0$, hence $w_Ce\neq0$. If $e\in\Ann(\D)$, then $we=0$ for all morphisms $w\colon C\to D$ with $D\in\D$. In particular, $\pi_{e'}w_Ce=w_{e'}e=0$ for all $e'\in S_C$. Since the family of the canonical projections $\{\pi_{e'}\mid e'\in S_C\}$ is monomorphic, it follows that $w_Ce=0$.

(2) Let $u\colon C\to P$ be a morphism. For $B\in\Tc$, the subgroup $\Ker H(w_C)(B)$ of $\Hom_\T(B,C)$ consists of the morphisms $e\colon B\to C$ such that $w_Ce=0$, i.e.\ $e\in\Ann(\D)$, by (1). Since $P\in\Def(\D)$, we have $ue=0$ for all these morphisms. Since the kernels in $\Mod \Tc$ are computed component-wise, we obtain $\Ker H(w_C)\subseteq\Ker H(u)$.

Then $H(u)$ induces a morphism $\bar u\colon\Img H(w_C)\to H(P)$.
Since $H(P)$ is injective, $\bar u$ can be extended to a morphism $\hat u\colon H(Y_C)\to H(P)$. All these data can be represented in the following commutative diagram:
\[
\begin{tikzcd}
\Ker H(w_C)\arrow[r,hook]&H(C)\arrow[r,two heads]\arrow[d,"H(u)"']&\Img H(w_C)\arrow[r,hook]\arrow[dl,dashed,"\bar u"']&H(Y_C)\arrow[dll,dashed,"\hat u"]\\
&H(P)&&
\end{tikzcd}
\]
Since $P$ is pure-injective, there exists a morphism $g\colon Y_C\to P$ such that $\hat u=H(g)$. Since $H(gw_C)=\hat u H(w_C)=H(u)$ and $C$ is compact, it follows that $gw_C=u$.
\end{proof}

\begin{proposition}\label{prop:def}
Let $\D$ be a class of objects of $\T$. A pure-injective object is in $\Def(\D)$ if and only if it is a pure quotient of a product of objects of $\D$.
\end{proposition}

\begin{proof}
The pure quotients of the products of objects of $\D$ are in $\Def(\D)$, by Lemma~\ref{lem:closure}.

Conversely, let $P\in\Def(\D)$ be pure-injective. We fix a skeleton $\mathcal S$ of $\Tc$, and we denote by $U$ the set of all morphisms $u\colon C_u\to P$ with $C_u\in\mathcal S$. By Lemma~\ref{lem:approx}, for every $u\in U$ there is a morphism $g_u\colon Y_{C_u}\to P$ such that $g_uw_{C_u}=u$. Let $Y=\prod_{u\in U}Y_{C_u}$, let $\kappa\colon\bigoplus_{u\in U}Y_{C_u}\to Y$ be the canonical morphism, and let $f\colon\bigoplus_{u\in U}Y_{C_u}\to P$ be the morphism induced by the family $\{g_u\mid u\in U\}$. Since $\kappa$ is a pure monomorphism and $P$ is pure-injective, there exists  $g\colon Y\to P$ such that $g\kappa=f$. For $u\in U$ we denote by $j_u\colon Y_{C_u}\to Y$ the canonical morphism (i.e.\ the composition of $\kappa$ with the canonical morphism $Y_{C_u}\to\bigoplus_{v\in U}Y_{C_v}$). Then $gj_u=g_u$ for all $u\in U$.

We prove that $g$ is a pure epimorphism. For this, it is enough to prove that every object from the skeleton $\mathcal S$ is projective with respect to $g$. Therefore, we have to prove that every morphism $u\colon C_u\to P$ factorizes through $g$.
Since $u=g_uw_{C_u}$ and $g_u=gj_u$, it follows that $u=g(j_uw_{C_u})$. Hence $P$ is a pure quotient of $Y$, which is a product of objects of $\D$.
\end{proof}

In Proposition~\ref{prop:def} we cannot remove the hypothesis that the object is pure-injective, see Example~\ref{ex:padic}(1). Therefore, in order to describe all objects of $\Def(\D)$ we also need pure subobjects. The next corollary shows that it is enough to use every closure property only once, in the order products, pure quotients, pure subobjects, and that the pure quotients can be chosen pure-injective.

\begin{corollary}\label{cor:def}
Let $\D$ be a class of objects of $\T$. Then $\Def(\D)$ is the class of the pure subobjects of the pure-injective pure quotients of the products of objects of $\D$.
\end{corollary}

\begin{proof}
By Lemma~\ref{lem:closure}, all these pure subobjects are in $\Def(\D)$. Conversely, every $X\in\Def(\D)$ is a pure subobject of its pure-injective envelope, which is in $\Def(\D)$ by Lemma~\ref{lem:closure}, and we apply Proposition~\ref{prop:def}.
\end{proof}

\begin{proof}[Proof of Theorem~\ref{thm:main}]
By Lemma~\ref{lem:closure}, it is enough to prove that if (3) is true then $\D=\Def(\D)$. If $X\in\Def(\D)$, we use Corollary~\ref{cor:def} to observe that $X$ is a pure subobject of a pure-injective object $P$ which is a pure quotient of a product $Y$ of objects of $\D$. Hence $X\in\D$, and the proof is complete.
\end{proof}

Now we show that in Theorem~\ref{thm:main} the pure quotients can be replaced by double duals. For an additive functor $M$ from $\Tc$ or $(\Tc)^{\mathrm{op}}$ to $\mathrm{Ab}$ let $M^+=\Hom_\Z(M(-),\Q/\Z)$. If $N\colon\Tc\to\mathrm{Ab}$ is a homological functor, then $N$ is flat, by \cite[Lemma~1.5 and Remark~1.6]{KrauseCoherent} (applied to the triangulated category $(\Tc)^{\mathrm{op}}$). Therefore $N^+$ is an injective object of $\Mod\Tc$.

Let $X\in\T$. The functor $H(X)^+$ is homological, hence $H(X)^{++}$ is injective. Since $H$ is homological and preserves the coproducts, the functor
\[
\Hom(H(-),H(X)^{++})\colon\T^{\mathrm{op}}\to\mathrm{Ab}
\]
is cohomological and it sends the coproducts to products. By the Brown representability theorem \cite[Theorem~3.4.16]{KrauseBook}, it is isomorphic to $\Hom_\T(-,X^{++})$ for an object $X^{++}$ of $\T$, which is unique up to isomorphism. We call $X^{++}$ the \emph{double dual} of $X$. If we restrict this isomorphism to $\Tc$, we obtain $H(X^{++})\cong H(X)^{++}$, by the Yoneda lemma. In particular, $X^{++}$ is pure-injective, hence the canonical monomorphism $H(X)\to H(X)^{++}$ is induced by a pure monomorphism $X\to X^{++}$. If $\T$ has an Auslander--Gruson--Jensen duality $Q$, in the sense of \cite[Definition~6.9]{BirdWilliamsonDuality}, then $X^{++}\cong Q^2(X)$. For instance, if $\T=\mathbf D(R)$, then $X^{++}$ is the double dual with respect to $\mathbf R\!\Hom_\Z(-,\Q/\Z)$.

\begin{lemma}\label{lem:dual}
\begin{enumerate}
\item If $\D$ is a definable subcategory of $\T$ and $X\in\T$, then $X\in\D$ if and only if $X^{++}\in\D$.
\item If $X$ is a pure subobject or a pure quotient of $Y$, then $X^{++}$ is a direct summand of $Y^{++}$.
\item If $(X_i)_{i\in I}$ is a family of objects of $\T$, then $\prod_iX_i^{++}$ is a direct summand of $\bigl(\bigoplus_iX_i\bigr)^{++}$.
\end{enumerate}
\end{lemma}

\begin{proof}
(1) Since $H(X^{++})\cong H(X)^{++}$, we have $\Hom_\T(C,X^{++})\cong\Hom_\T(C,X)^{++}$, naturally in $C\in\Tc$. Moreover, a homomorphism $\alpha$ of abelian groups is zero if and only if $\alpha^{++}=0$, since $\Q/\Z$ is an injective cogenerator of $\mathrm{Ab}$. Therefore, for every morphism $e$ of $\Tc$ we have $\Hom_\T(e,X)=0$ if and only if $\Hom_\T(e,X^{++})=0$, and we apply Proposition~\ref{prop:ann}(1).

(2) Let $K\to Y\to Z\to\Sigma K$ be a triangle such that $K\to Y$ is a pure monomorphism. The sequence $0\to H(K)^{++}\to H(Y)^{++}\to H(Z)^{++}\to0$ is exact, and it splits since $H(K)^{++}$ is injective. Since $K^{++}$, $Y^{++}$ and $Z^{++}$ are pure-injective, it follows that $K^{++}$ and $Z^{++}$ are direct summands of $Y^{++}$.

(3) Since $H$ preserves the coproducts, $H\bigl(\bigoplus_iX_i\bigr)^+\cong N=\prod_iH(X_i)^+$. Let $N'=\bigoplus_iH(X_i)^+$. The functor $N/N'$ is the directed colimit of the products $\prod_{i\in I\setminus J}H(X_i)^+$, where $J$ runs over the finite subsets of $I$, hence it is homological. Then $(N/N')^+$ is injective, and the exact sequence $0\to(N/N')^+\to N^+\to(N')^+\to0$ splits. We have $N^+\cong H\bigl((\bigoplus_iX_i)^{++}\bigr)$ and $(N')^+\cong\prod_iH(X_i)^{++}\cong H\bigl(\prod_iX_i^{++}\bigr)$. Since $\bigl(\bigoplus_iX_i\bigr)^{++}$ and $\prod_iX_i^{++}$ are pure-injective, the conclusion follows.
\end{proof}

\begin{corollary}\label{cor:double}
Let $\D$ be a class of objects of $\T$. An object $X$ is in $\Def(\D)$ if and only if $X^{++}$ is a direct summand of $Y^{++}$, where $Y$ is a product of objects of $\D$.
\end{corollary}

\begin{proof}
If $X\in\Def(\D)$, then, by Corollary~\ref{cor:def}, $X$ is a pure subobject of a pure quotient $P$ of a product $Y$ of objects of $\D$. By Lemma~\ref{lem:dual}(2), $X^{++}$ is a direct summand of $P^{++}$, and $P^{++}$ is a direct summand of $Y^{++}$. Conversely, if $X^{++}$ is a direct summand of $Y^{++}$, where $Y$ is a product of objects of $\D$, then $Y^{++}\in\Def(\D)$ by Lemma~\ref{lem:dual}(1). It follows that $X^{++}\in\Def(\D)$, and therefore $X\in\Def(\D)$.
\end{proof}

We say that a class $\D$ is \emph{closed under double duals} if $X^{++}\in\D$ for all $X\in\D$.

\begin{proposition}\label{prop:double}
The following are equivalent for a subcategory $\D$ of $\T$:
\begin{enumerate}
\item $\D$ is definable,
\item $\D$ is closed under products, pure subobjects and double duals,
\item $\D$ is closed under coproducts, pure subobjects and double duals.
\end{enumerate}
\end{proposition}

\begin{proof}
(1)$\Rightarrow$(3) follows from Lemma~\ref{lem:closure} and Lemma~\ref{lem:dual}(1).

(3)$\Rightarrow$(2). Let $(X_i)_{i\in I}$ be a family of objects of $\D$. By (3), $\bigl(\bigoplus_iX_i\bigr)^{++}\in\D$, and $\prod_iX_i^{++}\in\D$ by Lemma~\ref{lem:dual}(3). Since a product of pure monomorphisms is a pure monomorphism, $\prod_iX_i$ is a pure subobject of $\prod_iX_i^{++}$. Hence $\prod_iX_i\in\D$.

(2)$\Rightarrow$(1). Let $Y\to Z$ be a pure epimorphism with $Y\in\D$. By Lemma~\ref{lem:dual}(2), $Z^{++}$ is a direct summand of $Y^{++}\in\D$. Then $Z^{++}\in\D$, and $Z\in\D$ since it is a pure subobject of $Z^{++}$. Hence $\D$ is closed under pure quotients, and we apply Theorem~\ref{thm:main}.
\end{proof}

If $\T$ is the base of a strong and stable derivator and it has an Auslander--Gruson--Jensen duality, then a version of Corollary~\ref{cor:double} and the equivalence (1)$\Leftrightarrow$(2) can be found in \cite[Proposition~6.22 and Corollary~6.23]{BirdWilliamsonDuality}.

\section{Consequences}\label{sec:cons}

A subcategory of $\Mod\Tc$ is \emph{essentially closed} if it is closed under coproducts, subobjects and injective envelopes. This is \cite[Definition~3.1]{KrauseBoolean}, since for a class closed under subobjects the closure under injective envelopes is equivalent to the closure under essential extensions. A torsion pair is \emph{of finite type} if its torsion-free class is closed under directed colimits. For a subcategory $\mathcal Y$ of $\Mod\Tc$ let $H^{-1}(\mathcal Y)=\{X\in\T\mid H(X)\in\mathcal Y\}$. For a subcategory $\mathcal K$ of $\T$ let $H(\mathcal K)$ be the class of the objects isomorphic to $H(X)$, $X\in\mathcal K$, and let $\operatorname{Sub}H(\mathcal K)$ be the class of the subobjects of the objects of $H(\mathcal K)$.

\begin{lemma}\label{lem:sub}
Let $\mathcal K$ be a subcategory of $\T$ closed under pure subobjects and pure-injective envelopes. Then
\[
\mathcal K=H^{-1}(H(\mathcal K))=H^{-1}(\operatorname{Sub}H(\mathcal K)),
\]
and $\operatorname{Sub}H(\mathcal K)$ is closed under injective envelopes.
\end{lemma}

\begin{proof}
Since $\mathcal K$ is closed under pure-injective envelopes, every $M\in\operatorname{Sub}H(\mathcal K)$ is a subobject of $H(P)$ for a pure-injective object $P\in\mathcal K$. The injective envelope of $M$ is a direct summand of $H(P)$, hence it is in $\operatorname{Sub}H(\mathcal K)$.

The inclusions $\mathcal K\subseteq H^{-1}(H(\mathcal K))\subseteq H^{-1}(\operatorname{Sub}H(\mathcal K))$ are obvious. Let $X\in H^{-1}(\operatorname{Sub}H(\mathcal K))$. Then there is a monomorphism $H(X)\to H(P)$ with $P\in\mathcal K$ pure-injective. Since $P$ is pure-injective, it is induced by a pure monomorphism $X\to P$, and therefore $X\in\mathcal K$.
\end{proof}

\begin{theorem}\label{thm:classes}
The assignments $\mathcal Y\mapsto H^{-1}(\mathcal Y)$ and $\mathcal K\mapsto\operatorname{Sub}H(\mathcal K)$ induce mutually inverse bijections between:
\begin{enumerate}
\item the essentially closed subcategories of $\Mod\Tc$, and the subcategories of $\T$ closed under coproducts, pure subobjects and pure-injective envelopes,
\item the torsion-free classes of the hereditary torsion pairs of $\Mod\Tc$, and the subcategories of $\T$ closed under products, pure subobjects and pure-injective envelopes,
\item the torsion-free classes of the hereditary torsion pairs of finite type of $\Mod\Tc$, and the subcategories of $\T$ closed under products, pure subobjects and pure quotients.
\end{enumerate}
\end{theorem}

\begin{proof}
(1) Let $\mathcal Y$ be essentially closed. Since $H$ preserves the coproducts and sends the pure-injective envelopes to injective envelopes, $H^{-1}(\mathcal Y)$ has the closure properties from (1). We have $\mathcal Y=\operatorname{Sub}H(H^{-1}(\mathcal Y))$. Indeed, if $M\in\mathcal Y$, then its injective envelope is in $\mathcal Y$ and it is isomorphic to $H(P)$ for an object $P$, hence $P\in H^{-1}(\mathcal Y)$. The other inclusion is obvious.

Conversely, let $\mathcal K$ be a subcategory of $\T$ as in (1). By Lemma~\ref{lem:sub}, $\mathcal K=H^{-1}(\operatorname{Sub}H(\mathcal K))$ and $\operatorname{Sub}H(\mathcal K)$ is closed under injective envelopes. Since $\mathcal K$ is closed under coproducts and $H$ preserves them, $\operatorname{Sub}H(\mathcal K)$ is essentially closed.

(2) The torsion-free classes of the hereditary torsion pairs are the essentially closed subcategories closed under products \cite[Lemma~3.11]{KrauseBoolean}. A subcategory of $\T$ closed under products and pure subobjects is closed under coproducts. Since $H$ preserves the products, if $\mathcal Y$ is closed under products then $H^{-1}(\mathcal Y)$ is closed under products, and if $\mathcal K$ is closed under products then $\operatorname{Sub}H(\mathcal K)$ is closed under products.

(3) By \cite[Theorem~3.6]{PrestWagstaffe}, the definable subcategories of $\T$ are the subcategories $H^{-1}(\mathcal Y)$, where $\mathcal Y$ is a torsion-free class as in (3). The conclusion follows from (2) and Theorem~\ref{thm:main}.
\end{proof}

These bijections are compatible with the inclusions:
\[
\begin{tikzcd}[column sep=1.8em,row sep=1.8em]
\classbox{essentially closed\\subcategories of $\Mod\Tc$}\arrow[r,"H^{-1}"]&\classbox{subcategories of $\T$ closed\\under coproducts, pure subobjects\\and pure-injective envelopes}\\
\classbox{torsion-free classes\\of the hereditary\\torsion pairs of $\Mod\Tc$}\arrow[u,hook]\arrow[r,"H^{-1}"]&\classbox{subcategories of $\T$ closed\\under products, pure subobjects\\and pure-injective envelopes}\arrow[u,hook]\\
\classbox{torsion-free classes\\of the hereditary torsion pairs\\of finite type of $\Mod\Tc$}\arrow[u,hook]\arrow[r,"H^{-1}"]&\classbox{subcategories of $\T$ closed\\under products, pure subobjects\\and pure quotients}\arrow[u,hook]
\end{tikzcd}
\]
The bijection (3) is a form of the fundamental correspondence of Krause \cite[Section~7]{KrauseCoherent}, see also \cite[Proposition~8.17]{SaorinStovicek}, and (1) is the version for $\T$ of \cite[Theorem~6.6]{KrauseBoolean}.

For a pure-injective object $E$ let $\Prod(E)$ be the class of the direct summands of products of copies of $E$, and let $\C(E)$ be the class of the pure subobjects of the objects of $\Prod(E)$. Since every hereditary torsion pair of $\Mod\Tc$ is cogenerated by an object $H(E)$, with $E$ pure-injective, the subcategories of $\T$ from (2) are the classes $\C(E)$. If $\C(E)$ is definable, i.e.\ $\C(E)=\Def(E)$, then $E$ is called an \emph{elementary cogenerator}, see \cite[Section~5]{Laking}. By (3), this is equivalent to the fact that the torsion pair cogenerated by $H(E)$ is of finite type. By Corollary~\ref{cor:def}, it is also equivalent to the fact that all pure-injective pure quotients of the products of copies of $E$ are in $\Prod(E)$, since the pure-injective objects of $\C(E)$ are the objects of $\Prod(E)$. The vertical inclusions of the diagram can be strict:

\begin{example}\label{ex:padic}
Let $\T=\mathbf D(\Z)$ and let $p$ be a prime number. We identify the abelian groups with the complexes concentrated in degree $0$. These complexes are closed under products, coproducts, pure subobjects and pure quotients, since the pure monomorphisms and the pure epimorphisms induce monomorphisms, respectively epimorphisms, in cohomology. The compact objects of $\T$ are the finite direct sums of shifts of finitely generated groups. It follows that a short exact sequence of abelian groups is pure if and only if $H$ sends it to a short exact sequence, and a group is pure-injective if and only if it is a pure-injective object of $\T$. Therefore, it is enough to work in the category of abelian groups.

(1) Let $E=\widehat{\Z}_p$ be the group of $p$-adic integers. The group $E^{\mathbb N}/E^{(\mathbb N)}$ is pure-injective \cite[Corollary~42.2]{Fuchs}, and it is a pure quotient of $E^{\mathbb N}$. It is not in $\Prod(E)$, since the class of $(p^n)_n$ is non-zero and it is divisible by all powers of $p$. Hence $E$ is not an elementary cogenerator. Moreover, the localization $\Z_{(p)}$ is a pure subobject of $E$, hence it is in $\Def(E)$. But it is not a pure quotient of a product of copies of $E$, since all homomorphisms $E^I\to E$ are $\widehat{\Z}_p$-linear, and their non-zero images are not contained in $\Z_{(p)}$. Therefore, in Proposition~\ref{prop:def} we cannot remove the hypothesis that the object is pure-injective.

(2) The class of the divisible $p$-groups is closed under coproducts, pure subobjects, pure quotients and pure-injective envelopes, but it is not closed under products, see also \cite[Remark~6.12]{KrauseBoolean}.

These examples show that in Theorem~\ref{thm:main}(2) the products cannot be replaced by the coproducts, in contrast with Proposition~\ref{prop:double}. In particular, the class from (2) is not closed under double duals. Moreover, the class $\C(E)$ from (1) shows that neither the pure quotients from Theorem~\ref{thm:main}(2) nor the double duals from Proposition~\ref{prop:double} can be replaced by the pure-injective envelopes.
\end{example}

\begin{remark}\label{rem:applications}
The following results use the characterization of the definable subcategories, and they were proved for categories with an enhancement. By Theorem~\ref{thm:main}, this hypothesis can be removed if we replace the closure under directed homotopy colimits by the closure under pure quotients:
\begin{enumerate}
\item \cite[Theorem~4.10]{BreazRafiliu}, on product-complete objects; for the endofinite objects see also \cite[Corollary~3.6]{Rafiliu},
\item \cite[Corollary~6.19, Proposition~6.22 and Corollary~6.23]{BirdWilliamsonDuality}, on duality pairs,
\item \cite[Lemmas~2.12 and~2.13]{HrbekTilting}, on the hearts of (co)tilting objects,
\item \cite[Corollary~1.7]{BazzoniHrbek}, \cite[Theorem~4.6]{Laking}, \cite[Remark~8.9 and Theorem~8.26]{SaorinStovicek}, on definable co-aisles,
\item \cite[Proposition~6.3, Corollary~6.6 and Proposition~6.9]{LakingVitoria}, on TTF classes.
\end{enumerate}
In (4) we use \cite[Corollary~8.13]{SaorinStovicek}: the corresponding hearts are Grothendieck categories. In (5) we use the fact that a triangulated subcategory closed under pure subobjects is closed under pure quotients, and the implication (6)$\Rightarrow$(2) of \cite[Proposition~6.3]{LakingVitoria} follows from \cite[Proposition~4.5]{AMV}.
\end{remark}

\section*{Acknowledgement}
During the preparation of this work the author used Claude (Anthropic), for finding and writing proofs and examples, searching and checking the literature, and editing the
\LaTeX{} source. The author takes full responsibility for the content of the paper.

This work was supported by a grant of the Ministry
of Research, Innovation and Digitization, CNCS - UEFISCDI, project number
PN-IV-P1-PCE-2023-0060, within PNCDI IV.

\end{document}